\documentclass[11pt]{amsart}
\usepackage{amsmath,amssymb,booktabs}
\usepackage[letterpaper,margin=0.9in]{geometry}
\usepackage[colorlinks=true,linkcolor=blue,citecolor=blue,urlcolor=blue]{hyperref}
\newtheorem{theorem}{Theorem}[section]
\newtheorem{lemma}[theorem]{Lemma}
\newtheorem{corollary}[theorem]{Corollary}
\newtheorem{proposition}[theorem]{Proposition}
\newcommand{\ind}{\mathbf{1}}
\title[Quantitative Balog--Szemer\'edi--Gowers bounds]{Quantitative Balog--Szemer\'edi--Gowers Bounds via Truncated Energies}
\author{Yao Zhi}
\email{ericyao2026@gmail.com}
\begin{document}
\begin{abstract}
Let $A$ be a nonempty finite subset of an abelian group with additive energy at least $|A|^3/K$. For every fixed $\varepsilon\in(0,1)$, we show that there exists a subset $A'\subseteq A$ such that $|A'|\ge (1-\varepsilon)K^{-1/2}|A|$ and $|A'-A'|\ll_\varepsilon K^{157/43}|A'|$. This improves the difference-set bound of Reiher and Schoen while preserving their essentially optimal subset size, and sharpens both bounds of Bloom. We also obtain further improvements in the difference-set exponent by relaxing the subset-size requirement.
\end{abstract}
\maketitle
\section{Introduction}
Throughout, all sets are finite subsets of an abelian group $G$. We write $\ind_A$ for the indicator function of a set $A$. For functions $f,g:G\to\mathbb R$ of finite support, put
\[
(f*g)(x)=\sum_y f(x-y)g(y),
\]
where the sum is taken over $G$. For sets $A,B\subseteq G$, write
\[
r_{A-B}=\ind_A*\ind_{-B},\qquad E_j(A)=\sum_x r_{A-A}(x)^j.
\]
In particular, $E_2(A)$ is the additive energy of $A$. We use $f\ll g$ and $f=O(g)$ with absolute implied constants unless dependence on parameters is indicated by subscripts.

Balog and Szemer\'edi \cite{BS} showed that a set with large additive energy contains a large subset with small doubling, although their quantitative bounds were rather weak. Gowers \cite[Proposition 12]{Gowers} obtained the first polynomial bounds. To compare these quantitative results, we call a pair of exponents $(\alpha,\beta)$ admissible if, for every nonempty finite set $A$ in an abelian group with $E_2(A)\ge K^{-1}|A|^3$, $K\ge1$, there exists a nonempty subset $A'\subseteq A$ satisfying
\[
|A'|\gg K^{-\alpha}|A|,\qquad |A'-A'|\ll K^\beta|A'|,
\]
where the implied constants may depend on $\alpha$ and $\beta$ but not on $A$ or $K$.

The proof of Gowers \cite[Proposition 12]{Gowers} yields the admissible pair $(12,36)$. Balog \cite{Balog} improved this to $(1,6)$, and Schoen \cite{Schoen} further improved it to $(1,4)$. Reiher and Schoen \cite[Theorem 1.2]{RS} established $(1/2,4)$, with the stronger size guarantee $|A'|\ge(1-\varepsilon)K^{-1/2}|A|$ for every fixed $\varepsilon\in(0,1)$. Bloom \cite[Theorem 8]{Bloom} obtained the admissible pair $(100/81+\varepsilon,100/27+\varepsilon)$ for every $\varepsilon>0$.

Our main result is the following.

\begin{theorem}\label{thm:main}
Let $A$ be a nonempty finite subset of an abelian group, and suppose that $E_2(A)\ge K^{-1}|A|^3$, where $K\ge1$. For every $\varepsilon\in(0,1)$ there exists a nonempty subset $A'\subseteq A$ such that
\[
|A'|\ge(1-\varepsilon)K^{-1/2}|A|,\qquad |A'-A'|\ll_\varepsilon K^{157/43}|A'|.
\]
\end{theorem}

By relaxing the size requirement, we obtain further improvements in the difference-set bound.
\begin{theorem}\label{thm:range}
Under the hypotheses of Theorem~\ref{thm:main}, for every $1/2\le\alpha\le12/13$ and every $\varepsilon\in(0,1)$, there exists a nonempty subset $A'\subseteq A$ such that
\[
|A'|\ge(1-\varepsilon)K^{-\alpha}|A|,\qquad |A'-A'|\ll_\varepsilon K^{\beta(\alpha)}|A'|,
\]
where the admissible exponents are given by Table~\ref{tab:exponents}. The implied constant depends only on $\varepsilon$ and is uniform in $\alpha$.
\end{theorem}
\begin{table}[h]
\centering
\begin{tabular}{cc}
\toprule
Range of $\alpha$ & $\beta(\alpha)$\\
\midrule
$[1/2,26/51]$ & $(166-18\alpha)/43$\\
$[26/51,14/17]$ & $62/17$\\
$[14/17,12/13]$ & $(50-12\alpha)/11$\\
\bottomrule
\end{tabular}
\caption{Admissible exponents in Theorem~\ref{thm:range}.}\label{tab:exponents}
\end{table}

Our proof combines ideas of Reiher and Schoen \cite{RS} with the extraction and collision arguments of Bloom \cite{Bloom}. Rather than working with Bloom's control parameter, we work directly with truncated energies. We develop a weighted collision argument that retains local density information and permits two complementary extractions from the same fibre. Combining their bounds eliminates the dependence on the fibre size.

For large subsets, the failure of the desired extraction yields bounds on the truncated energies, which we use in the collision argument. We then sum the resulting bounds on the energy of each multiplicity layer geometrically. For smaller subsets, a single truncation and an unweighted collision count suffice.

\section{Preliminaries}
Fix a nonempty set $A\subseteq G$ and put
\[
n=|A|,\qquad \tau=\frac{E_2(A)}{n^3},\qquad e=\frac{E_3(A)}{n^4}.
\]
Cauchy--Schwarz and $r_{A-A}\le n$ give $0<\tau^2\le e\le\tau\le1$. Write $w=r_{A-A}$, so that $w(-x)=w(x)$ and $\sum_x w(x)=n^2$. For $0<t\le1$ set
\[
D_t=\{x:w(x)\ge tn\},\qquad N(t)=|D_t|/n,
\]
and define the truncated energies
\[
L(t)=n^{-3}\sum_{w(x)<tn}w(x)^2,\qquad H(t)=n^{-3}\sum_{w(x)\ge tn}w(x)^2.
\]
Thus $L(t)+H(t)=\tau$. For a nonempty subset $X\subseteq A$, we also write
\[
e_X=\frac{E_3(X)}{n^4},\qquad N_X(t)=\frac1n|\{x:r_{X-X}(x)\ge tn\}|.
\]
These quantities are normalized with respect to $n=|A|$, rather than $|X|$. We have the elementary estimates
\begin{equation}\label{eq:elementary}
N(t)\le t^{-1},\qquad N(t)\le\tau t^{-2},\qquad L(t)\le t.
\end{equation}

We first give two elementary lemmas for extracting subsets with small difference sets from information about popular differences.

\begin{lemma}\label{lem:prune}
Let $X,Z$ be nonempty finite sets and let $D$ be finite. Write $b$ for the number of pairs $(x,z)\in X\times Z$ with $x-z\notin D$, and put
\[
X_0=\{x\in X:|\{z\in Z:x-z\notin D\}|\le |Z|/4\}.
\]
Then
\[
|X\setminus X_0|\le 4b/|Z|,\qquad |X_0-X_0|\le2|D|^2/|Z|.
\]
In particular, if $Z=X$ and $b\le\delta|X|^2$, where $0\le\delta<1/8$, then
\[
|X_0|\ge(1-4\delta)|X|,\qquad \frac{|X_0-X_0|}{|X_0|}\ll\frac{|D|^2}{|X|^2}.
\]
\end{lemma}
\begin{proof}
Every deleted vertex accounts for more than $|Z|/4$ bad pairs, giving the first bound. For each $a,b'\in X_0$, at least $|Z|/2$ choices of $z\in Z$ satisfy $a-z,b'-z\in D$. For each difference $d\in X_0-X_0$, fix one pair $(a,b')$ with $a-b'=d$. The corresponding choices of $z$ give distinct representations $d=(a-z)-(b'-z)$ in $D-D$. Representations for distinct $d$ are disjoint, so $|X_0-X_0||Z|/2\le|D|^2$. The last assertion follows since $|X_0|>|X|/2$ in that case.
\end{proof}

\begin{lemma}\label{lem:threshold}
Let $0<t,u\le1$ and $0<\xi<1/2$. If $H(u)>0$ and $L(t)\le\xi H(u)/8$, then there is a nonempty subset $A'\subseteq A$ with
\[
|A'|\ge(1-\xi)un,\qquad \frac{|A'-A'|}{|A'|}\ll\frac{N(t)^2}{u^2}.
\]
\end{lemma}
\begin{proof}
For $x\in G$ let $A_x=A\cap(A+x)$. Then $|A_x|=w(x)$ and, for each $d\in G$,
\[
\sum_x r_{A_x-A_x}(d)=w(d)^2.
\]
Indeed, for any ordered pair $(a,b)\in A^2$ with $a-b=d$, there are exactly $w(d)$ choices of $x$ such that $a-x,b-x\in A$. See also Reiher and Schoen \cite[Lemma 3.1]{RS}.

Let $b_x$ count ordered pairs in $A_x^2$ with difference outside $D_t$. Then
\[
\sum_{x\in D_u}b_x\le n^3 L(t),\qquad \sum_{x\in D_u}|A_x|^2=n^3H(u).
\]
By weighted averaging, some $x\in D_u$ satisfies $b_x/|A_x|^2\le L(t)/H(u)\le\xi/8$. Apply Lemma~\ref{lem:prune} with $X=Z=A_x$, $D=D_t$ and $\delta=\xi/4$, using $|A_x|\ge un$.
\end{proof}

For later use in the collision argument, we also need an extraction principle based on convolution moments and its incidence formulation.

\begin{lemma}\label{lem:witness}
Let $B,C$ be nonempty finite sets, put $b=|B|$ and $r=\ind_A*\ind_B$. Suppose that $r(x)\ge R>0$ for $x\in C$ and that
\[
\sum_{x\in C}r(x)^3\ge\Lambda n^2b^2
\]
for some $\Lambda>0$. For each $0<\eta<1/2$ there exists a nonempty $A'\subseteq A$ with
\[
|A'|\ge(1-\eta)R,\qquad |A'-A'|\ll_\eta\Lambda^{-2}|A'|.
\]
\end{lemma}
\begin{proof}
For $x\in C$ set $Y_x=B\cap(x-A)$ and $T_x=\eta\Lambda n^2/(4r(x))$. Thus $|Y_x|=r(x)$. Let $D_x=\{d:w(d)\ge T_x\}$, and denote by $b_x$ the number of ordered pairs in $Y_x^2$ with difference outside $D_x$. This is a weighted variant of Bloom's witness argument \cite[Lemma 8 and Corollary 3]{Bloom}.

For a fixed pair $(y,z)\in B^2$ with difference $d=y-z$, there are at most $w(d)$ choices of $x$ with $y,z\in Y_x$. If the pair contributes to $b_x$, then $r(x)w(d)<\eta\Lambda n^2/4$. Hence the sum of $r(x)$ over all such $x$ is at most $\eta\Lambda n^2/4$. Summing over the $b^2$ pairs gives
\[
\sum_{x\in C}r(x)b_x\le\eta\Lambda n^2 b^2/4\le\frac\eta4\sum_{x\in C}r(x)^3.
\]
Choose $x\in C$ with $b_x\le\eta r(x)^2/4$ and put $X=x-Y_x\subseteq A$. By symmetry of $D_x$, Lemma~\ref{lem:prune} with $Z=X$, $D=D_x$ and $\delta=\eta/4$ gives $A'\subseteq X$ with $|A'|\ge(1-\eta)r(x)$ and, using $|D_x|\le n^2/T_x$,
\[
\frac{|A'-A'|}{|A'|}\ll\frac{|D_x|^2}{r(x)^2}\ll_\eta\Lambda^{-2}.
\]
\end{proof}

\begin{corollary}\label{cor:incidence}
Let $U,V,P$ be nonempty finite sets with $|U|=m$, $|V|=h$. If at least $\delta mh$ pairs $(u,v)\in U\times V$ satisfy $u-v\in P$, where $\delta>0$, then for $0<\xi<1/2$ some $U'\subseteq U$ satisfies
\[
|U'|\ge(1-\xi)\delta m,\qquad \frac{|U'-U'|}{|U'|}\ll_\xi\frac{|P|^4}{\delta^6m^2h^2}.
\]
\end{corollary}
\begin{proof}
Put $r=\ind_U*\ind_{-P}$ and $C=\{v\in V:r(v)\ge(1-\xi/2)\delta m\}$. Then $\sum_C r\ge\xi\delta mh/2$, so H\"older gives
\[
\sum_{v\in C}r(v)^3\ge(\xi\delta m/2)^3h.
\]
Apply Lemma~\ref{lem:witness} with base $U$, auxiliary set $-P$, $\eta=\xi/2$ and $\Lambda=(\xi\delta/2)^3mh/|P|^2$. The size follows from $(1-\xi/2)^2\ge1-\xi$.
\end{proof}

\section{Weighted collisions and extraction}
We develop a weighted version of Bloom's collision argument that retains information about local neighbourhood sizes.

For nonempty $X\subseteq A$ let $W=r_{X-X}$. Fix a nonempty set $S$ of size $sn$, and put
\[
d_b=|X\cap(b+S)|,\qquad M=\sum_{b\in X}d_b,\qquad C(y,z)=\sum_{a\in X}\ind_X(a-y)\ind_X(a-z).
\]
Let $\omega:X\to[0,1]$ be extended by zero outside $X$. For $\Omega\subseteq G$ write
\[
C_\omega(y,z)=\sum_{a\in X}\omega(a-y)\ind_X(a-z),\qquad P(\Omega)=n^{-4}\sum_{\substack{y,z\in S\\y-z\in\Omega}}W(y-z)C_\omega(y,z).
\]
For $d\in G$ put $S_d=S\cap(d+S)$ and $X_d=\{b\in X:b+d\in X\}$. Changing variables $b=a-y$ gives the identity
\begin{equation}\label{eq:fibre}
\sum_{y\in S_d}C_\omega(y,y-d)=\sum_{b\in X_d}\omega(b)|X\cap(b+S_d)|.
\end{equation}
Only finitely many terms contribute to $P(\Omega)$.

\begin{lemma}\label{lem:collision}
If $d_b\ge\lambda n>0$ for all $b\in X$, take $\omega(b)=\lambda n/d_b$. Then
\[
P(G)\ge\frac{\lambda^2}{s}\left(\frac{M}{n^2}\right)^2,\qquad P(\Omega)\le\lambda n^{-3}\sum_{d\in\Omega}W(d)^2.
\]
If $X=A$ and $\omega=\ind_A$, then
\begin{equation}\label{eq:unweighted}
P(G)\ge\mu^4/s,\qquad \mu=M/n^2=n^{-2}\sum_{d\in S}w(d).
\end{equation}
For every weight $0\le\omega\le1$ supported on $X$, we have $\sum_{y,z\in S}C_\omega(y,z)^2\le E_3(X)$.
\end{lemma}
\begin{proof}
We adapt the collision count in \cite[Lemma 11]{Bloom}. For $a\in X$ and $x\in S$ put
\[
f(a,x)=\sum_{y\in S}\omega(a-y)\ind_X(a-y+x).
\]
We have $\sum_{a\in X,x\in S}f(a,x)=\sum_{b\in X}\omega(b)d_b^2$. Expanding the square and extending the $x$-sum to $G$, we obtain
\begin{align*}
\sum_{a\in X,x\in S}f(a,x)^2
&\le\sum_{a\in X}\sum_{y,z\in S}\omega(a-y)\omega(a-z)W(y-z)\\
&\le\sum_{y,z\in S}W(y-z)C_\omega(y,z)=n^4P(G),
\end{align*}
where the last inequality uses $\omega(a-z)\le\ind_X(a-z)$. Hence Cauchy--Schwarz gives
\[
P(G)\ge\frac1s\left(n^{-3}\sum_{b\in X}\omega(b)d_b^2\right)^2.
\]
For $\omega(b)=\lambda n/d_b$, the sum is $\lambda nM$, giving the weighted lower bound. For $X=A$ and $\omega=\ind_A$, it is at least $M^2/n$ by Cauchy--Schwarz, giving \eqref{eq:unweighted}.

By \eqref{eq:fibre}, $|X_d|=W(d)$ and $|X\cap(b+S_d)|\le d_b$,
\[
P(\Omega)\le\max_{b\in X}\frac{\omega(b)d_b}{n}\,n^{-3}\sum_{d\in\Omega}W(d)^2.
\]
The maximum is $\lambda$ for the specified weight. Finally, $C_\omega\le C$ and expansion gives
\[
\sum_{y,z\in G}C(y,z)^2=\sum_{a,a'\in X}W(a-a')^2=E_3(X).
\]
\end{proof}

The key to the subsequent extraction is that the same fibre admits two complementary estimates with opposite dependences on its size. Combining them removes this dependence.

\begin{lemma}\label{lem:two}
Let $\omega$ be any weight as above. Suppose $P(\Omega)\ge L>0$ and
\[
E_3(X)\le Bn^4,\qquad \sum_{d\in\Omega}W(d)^2\le Dn^3,\qquad \sum_{d\in\Omega}W(d)^3\le En^4,
\]
where $B,D,E>0$. Some $Y\subseteq X$ has size at least $Ln/(8D)$ and satisfies
\begin{equation}\label{eq:two}
\frac{|Y-Y|}{|Y|}\ll\min\left\{\frac{s^8B^5E^4}{L^{11}},\left(\frac{s^{16}B^4E^5D^6}{L^{19}}\right)^{2/7}\right\}.
\end{equation}
\end{lemma}
\begin{proof}
Set $Q=L^2/B$, $\delta=1/100$, and $U=r_{S-S}$. For $d\in\Omega$ write $u_d=W(d)/n$ and $m_d=|S_d|/n$. Omit the indices where either is zero, as they contribute nothing to $P(\Omega)$. First discard the fibres with $m_d<\delta Qu_d/E$. The sum of $W(d)^2$ over the discarded incidences $(d,y)$ with $y\in S_d$ is at most
\[
\frac{\delta Q}{E}\sum_{d\in\Omega}W(d)^3\le\delta Qn^4.
\]
On each remaining fibre put
\[
h_d=\frac{\delta Qm_d}{4s^2u_d^2},\qquad H_d=\{r:U(r)\ge h_dn\}.
\]
Delete every $y\in S_d$ having more than $m_dn/4$ partners $y'\in S_d$ with $y-y'\notin H_d$. Denote the survivors by $T_d$ and set $T_d=\varnothing$ on discarded fibres. The second sum of discarded weights is at most
\[
\sum_d\frac{4W(d)^2}{m_dn}\sum_{y,y'\in S_d}\ind_{\{U(y-y')<h_dn\}}.
\]
For fixed $y,y'\in S$ with $r=y-y'$, at most $U(r)$ values of $d$ occur since $y-d,y'-d\in S$. For every contributing $d$,
\[
\frac{4W(d)^2}{m_dn}=\frac{4nu_d^2}{m_d}<\frac{\delta Qn^2}{s^2U(r)}.
\]
Summing over $d$ and then over the $s^2n^2$ pairs gives a cost at most $\delta Qn^4$. Let $\mathcal R$ be the set of incidences $(d,y)$ removed in the two steps. By Cauchy--Schwarz and Lemma~\ref{lem:collision}, the loss in $P(\Omega)$ is at most
\begin{align*}
 n^{-4}\left(\sum_{(d,y)\in\mathcal R}W(d)^2\right)^{1/2}
 \left(\sum_{y,z\in S}C_\omega(y,z)^2\right)^{1/2}
 &\le\sqrt{2\delta QB}<L/2.
\end{align*}

For each retained fibre put
\[
a_d=\frac1{nW(d)}\sum_{b\in X_d}\omega(b)|X\cap(b+T_d)|.
\]
By \eqref{eq:fibre} with the $y$-sum restricted to $T_d$, the surviving mass equals $n^{-3}\sum_d W(d)^2a_d$. It exceeds $L/2$, whereas
\[
 n^{-3}\sum_{d\in\Omega}W(d)^2\frac L4\left(\frac1D+\frac{u_d}{E}\right)\le\frac L2
\]
by the bounds on the second and third moments. Hence some $d$ satisfies
\begin{equation}\label{eq:a}
a_d\ge\frac L4\left(\frac1D+\frac{u_d}{E}\right).
\end{equation}
Fix such a fibre and abbreviate $a=a_d$, $u=u_d$, $m=m_d$.

First choose $b\in X_d$ with $|X\cap(b+T_d)|\ge an$. Lemma~\ref{lem:prune}, applied with both sets equal to $S_d$ and $D=H_d$, gives $|T_d-T_d|\le2|H_d|^2/(mn)$. Since $|H_d|\le s^2n/h_d$, the set $X\cap(b+T_d)$ has ratio at most
\[
\frac{2s^4}{ah_d^2m}\ll F:=\frac{s^8u^4}{Q^2m^3a}.
\]
Using $m\ge\delta Qu/E$ and $a\ge Lu/(4E)$ gives $F\ll s^8E^4/(Q^5L)$, the first bound in \eqref{eq:two}.

Second, there are at least $anW(d)$ pairs $(z,b)\in X\times X_d$ with $z-b\in T_d$, since $\omega\le1$. Apply Corollary~\ref{cor:incidence} with $U=X$, $V=X_d$, $P=T_d$, density $an/|X|\le1$ and $\xi=1/4$. The resulting subset of $X$ has size at least $3an/4$ and ratio
\[
\ll\frac{(mn)^4}{(an/|X|)^6|X|^2(un)^2}\le R:=\frac{m^4}{a^6u^2}.
\]
Both outputs have size at least $Ln/(8D)$. Take the one with smaller ratio. The fibre size cancels in
\[
\min(F,R)\le F^{4/7}R^{3/7}=\left(\frac{s^{16}u^5}{Q^4a^{11}}\right)^{2/7}.
\]
By \eqref{eq:a}, $(u/a)^5a^{-6}\ll E^5D^6/L^{11}$. Substituting $Q=L^2/B$ proves the second bound.
\end{proof}

\section{Bounds for large subsets}
We prove Theorem~\ref{thm:main} by distinguishing two cases according to the energy carried by differences of low multiplicity. If this contribution is small, a refinement of the argument of Reiher and Schoen suffices. Otherwise, we work with a suitable energy layer.

\subsection{Energy-layer retention}
\begin{lemma}\label{lem:large}
Let $0<t_0\le\sqrt\tau$ and $0<\zeta<1/8$. If $L(t_0)<\zeta\tau$, then some nonempty $A'\subseteq A$ satisfies
\[
|A'|\ge(1-4\zeta)\sqrt\tau\,n,\qquad |A'-A'|\ll_\zeta\tau^{-2}t_0^{-2}|A'|.
\]
\end{lemma}
\begin{proof}
Put $v=\sqrt\tau$. If $H(v)\ge\zeta\tau$, apply Lemma~\ref{lem:threshold} with $u=v$, $t=\zeta^2\tau/8$ and $\xi=\zeta$. Indeed $L(t)\le t\le\zeta H(v)/8$, and $N(t)\le t^{-1}$. The resulting subset has size at least $(1-\zeta)\sqrt\tau\,n$ and ratio $O_\zeta(\tau^{-3})$, which suffices since $t_0\le\sqrt\tau$.

Otherwise let $Q=\{d:t_0n\le w(d)<vn\}$, and put
\[
P_u=Q\cap D_u,\qquad M(u)=n^{-2}\sum_{d\in P_u}w(d).
\]
Integrating each summand gives
\[
(1-2\zeta)\tau\le n^{-3}\sum_{d\in Q}w(d)^2=t_0M(t_0)+\int_{t_0}^{v}M(u)\,du.
\]
Some $u\in[t_0,v]$ satisfies both
\[
M(u)\ge(1-3\zeta)v,\qquad u^2M(u)\ge\zeta\tau t_0/4.
\]
Otherwise $M(u)\le(1-3\zeta)v+\zeta\tau t_0/(4u^2)$ throughout, giving an upper bound of $(1-5\zeta/2)\tau$ for the preceding integral expression, a contradiction. Apply Corollary~\ref{cor:incidence} with $U=V=A$, $P=P_u$, $\delta=M(u)$ and $\xi=\zeta$. The size is at least $(1-\zeta)(1-3\zeta)vn$. Since $|P_u|\le nM(u)/u$, the ratio is $\ll_\zeta(u^2M(u))^{-2}\ll_\zeta\tau^{-2}t_0^{-2}$.
\end{proof}

\begin{lemma}\label{lem:retention}
Let $0<t\le1$, $S=\{d:tn/2\le w(d)<tn\}$, and suppose $S$ is nonempty. Put $\theta=(\tau n^3)^{-1}\sum_{d\in S}w(d)^2$. There is a nonempty subset $X\subseteq A$ such that, writing $W=r_{X-X}$,
\begin{equation}\label{eq:retention}
|S|\le4\theta\tau n/t^2,\qquad \min_{z\in X}|X\cap(z+S)|\ge\frac{\theta\tau n}{4t},\qquad \sum_{d\in S}W(d)\ge\frac{\theta\tau n^2}{2t}.
\end{equation}
\end{lemma}
\begin{proof}
Since $tn/2\le w(d)<tn$ on $S$, we have $|S|\le4\theta\tau n/t^2$ and $\sum_{d\in S}w(d)\ge\theta\tau n^2/t$. Starting from $A$, delete vertices with current degree below $\theta\tau n/(4t)$ in the relation $y-z\in S$. By symmetry, each deletion removes at most $\theta\tau n/(2t)$ ordered pairs. At least $\theta\tau n^2/(2t)>0$ pairs remain, proving the assertions.
\end{proof}

\subsection{Energy bounds}
To apply the collision estimates of Section 3, we derive bounds on the second and third energies under the assumption that the desired extraction fails.

For $X\subseteq A$ nonempty write $W=r_{X-X}$ and define
\[
F(z)=zN_X(z)\qquad(z>0),
\]
where $N_X$ is extended by zero beyond one. The first moment of $W$ gives
\begin{equation}\label{eq:F}
0\le F(z)\le1,\qquad \sum_{j\ge0}F(b\,2^{-kj})\le2\quad(b>0,\ k\ge1).
\end{equation}
For each $d$, the sum of the thresholds $b\,2^{-kj}$ at most $W(d)/n$ is at most $2W(d)/n$. Sum over $d$ and divide by $n$.

\begin{lemma}\label{lem:mixed}
Suppose $S,P$ are nonempty finite sets and
\[
\min_{x\in X}|X\cap(x+S)|\ge\lambda n,\qquad \sum_{d\in P}W(d)\ge\mu n^2
\]
with $\lambda,\mu>0$. For $0<z\le\lambda\mu n^2/(16|S||P|)$ some $Y\subseteq X$ satisfies
\[
|Y|\ge\lambda n/2,\qquad |Y-Y|/|Y|\ll N_X(z)^2/(\lambda\mu).
\]
If $S=P$ and only the second hypothesis holds, the same conclusion holds for $\lambda=\mu$ with size $\mu n/4$ in place of $\lambda n/2$.
\end{lemma}
\begin{proof}
Set $Y_x=X\cap(x+S)$, $Z_x=X\cap(x+P)$ and $X_*=\{x\in X:|Z_x|\ge\mu n/2\}$. In the first case, $\sum_{x\in X_*}|Z_x|\ge\mu n^2/2$ and $|Y_x|\ge\lambda n$. In the second case, Cauchy--Schwarz gives $\sum_{x\in X}|Z_x|^2\ge\mu^2n^3$, of which at most $\mu^2n^3/4$ comes from $X\setminus X_*$; here $Y_x=Z_x$ and $\lambda=\mu$. In either case,
\[
\sum_{x\in X_*}|Y_x||Z_x|\ge\lambda\mu n^3/2.
\]

Put $H=\{d:W(d)\ge zn\}$. At most $zn|S||P|$ triples $(x,y,z')$ with $y\in Y_x$, $z'\in Z_x$ have $y-z'\notin H$. Indeed fixing $y-x$ and $z'-x$ leaves fewer than $zn$ choices of $x$ for a bad pair. For some $x\in X_*$ at most one eighth of the pairs are bad. Lemma~\ref{lem:prune} applied to $Y_x,Z_x,H$ gives a set $Y$ with $|Y|\ge|Y_x|/2$ and $|Y-Y|\le2|H|^2/|Z_x|$. Using $|Z_x|\ge\mu n/2$ and $|Y_x|\ge\lambda n$ in the first case, or $Y_x=Z_x$ in the second, gives the assertions.
\end{proof}

\begin{lemma}\label{lem:energy}
Let $0<v\le1$ and $g\ge1$. Suppose no subset of $X$ of size at least $vn$ has difference-set ratio at most $g^2$. For $u=2^{-j}$, $j\ge0$, let
\[
P_u=\{d:un/2<W(d)\le un\},\quad p_u=|P_u|/n,\quad H=\bigcup_{up_u\ge8v}P_u,\quad L=\bigcup_{up_u<8v}P_u.
\]
Then
\begin{equation}\label{eq:energy}
n^{-4}\sum_H W^3\ll g^{-1},\qquad n^{-3}\sum_L W^2\ll\sqrt{ve_X}.
\end{equation}
If $S$ is nonempty with $\min_{x\in X}|X\cap(x+S)|\ge\lambda n$ and $\lambda\ge2v$, then
\begin{equation}\label{eq:energy2}
e_X\ll\frac{(|S|/n)^2}{\lambda^3g^2}.
\end{equation}
\end{lemma}
\begin{proof}
For each nonempty $P_u$ take $\mu=up_u/2$. If $up_u\ge8v$, the second case of Lemma~\ref{lem:mixed} with $P=P_u$ and $z=u^2/64$ gives size at least $vn$. Hence $g^2\ll N_X(z)^2/\mu^2$, or $u^3p_u\ll g^{-1}F(u^2/64)$. Sum by \eqref{eq:F}.

For the sparse layers, split at $u=R>0$. Since $W(d)>Rn/2$ on the layers with $u>R$,
\[
n^{-3}\sum_{d\in L}W(d)^2
\le\sum_{\substack{u\le R\\up_u<8v}}u^2p_u+\frac{2e_X}{R}
\ll vR+\frac{e_X}{R}.
\]
Taking $R=\sqrt{e_X/v}$ proves the second bound in \eqref{eq:energy}.

For \eqref{eq:energy2} put $s=|S|/n$ and apply the first case of Lemma~\ref{lem:mixed} to every nonempty $P_u$ with $z=\lambda u/(32s)$. Failure of extraction implies
\[
g^2\ll\frac{F(z)^2}{z^2\lambda\mu},\qquad u^3p_u\ll F(\lambda u/(32s))^2\frac{s^2}{\lambda^3g^2}.
\]
Now sum over $u$ using $F(z)^2\le F(z)$, \eqref{eq:F} and $e_X\le\sum_u u^3p_u$.
\end{proof}

\subsection{Proof of Theorem \ref{thm:main}}
We now combine the preceding estimates to bound the energy carried by each low-multiplicity layer. Summing these bounds geometrically allows us to avoid a logarithmic loss.

\begin{proposition}\label{prop:large}
For $1/2\le\alpha\le26/51$ and $0<\varepsilon<1$, there is a nonempty $A'\subseteq A$ of size at least $(1-\varepsilon)\tau^\alpha n$ with difference-set ratio
\[
\frac{|A'-A'|}{|A'|}\ll_\varepsilon\tau^{-(166-18\alpha)/43}.
\]
The implied constant is uniform in $\alpha$.
\end{proposition}
\begin{proof}
Put
\[
q=(83-9\alpha)/43,\qquad v=\tau^\alpha,\qquad g=\tau^{-q},\qquad t_0=(\tau g)^{-1}.
\]
In particular $17q\ge31$, $86q+18\alpha=166$, and $t_0\le\sqrt\tau$. Fix $\zeta=\varepsilon/10$. For $\tau$ bounded below in terms of $\varepsilon$, Lemma~\ref{lem:large} with cutoff $\zeta\tau/2$ suffices, since $L(\zeta\tau/2)\le\zeta\tau/2$. Hence we may assume $\tau$ sufficiently small in terms of $\varepsilon$. If $L(t_0)<\zeta\tau$, the same lemma at $t_0$ gives the desired result.

Suppose then that $L(t_0)\ge\zeta\tau$. Let $T\ge1$ be a constant to be chosen in terms of $\varepsilon$, and assume for a contradiction that every subset of $A$ of size at least $(1-\varepsilon)vn$ has difference-set ratio greater than $T^2g^2$. For $j\ge0$ put
\[
t_j=2^{-j}t_0,\quad S_j=\{d:t_jn/2\le w(d)<t_jn\},\quad \theta_j=\frac1{\tau n^3}\sum_{d\in S_j}w(d)^2.
\]
Then
\begin{equation}\label{eq:theta}
\sum_{j\ge0}\theta_j\ge\zeta.
\end{equation}
For a nonempty layer, suppress the index and write $x=t/t_0$, $s=|S|/n$ and $\lambda=\theta\tau/(4t)$. Apply Lemma~\ref{lem:retention} to obtain $X$ with $s\le4\theta\tau/t^2$, minimum degree at least $\lambda n$, and $M\ge2\lambda n^2$. With the weight of Lemma~\ref{lem:collision}, we have
\[
P(G)\ge4\lambda^4/s\ge2\ell,\qquad \ell=c\theta^3\tau^3/t^2,
\]
where $c>0$ is a sufficiently small absolute constant.

If $\lambda<2v$ or $\ell<8\tau v$, then
\[
\theta\ll vt/\tau+(vt^2/\tau^2)^{1/3}.
\]
Summing over these layers gives a contribution
\begin{equation}\label{eq:small}
\ll\tau^{\alpha+q-2}+\tau^{(\alpha+2q-4)/3},
\end{equation}
which tends to zero uniformly in $\alpha$. Indeed $q\ge31/17$ and $\alpha\ge1/2$. For all other layers, Lemma~\ref{lem:energy}, applied with $Tg$ in place of $g$, gives $e_X\ll s^2/(\lambda^3T^2g^2)\ll T^{-2}/(\theta gx)$ and hence, for a suitable absolute constant $C$,
\[
e_X\le B:=\frac{CT^{-2}}{\theta gx},\qquad n^{-4}\sum_{d\in H}W(d)^3\le\frac C{Tg}.
\] In Lemma~\ref{lem:two} we will take $D\le\tau$, so each output has size at least $vn$.

If $P(H)\ge\ell$, take $D=\tau$ and $E=C/(Tg)$ in the first bound of Lemma~\ref{lem:two}. Its output $Y$ satisfies
\begin{align*}
T^2<\frac{|Y-Y|}{g^2|Y|}&\ll s^8B^5(Tg)^{-4}\ell^{-11}g^{-2}\\
&\ll T^{-14}\theta^{-30}x\tau^{17q-31}.
\end{align*}
Since $17q\ge31$, this implies $\theta\ll T^{-8/15}x^{1/30}$. Summing over these layers gives $O(T^{-8/15})$.

If $P(H)<\ell$, then $P(L)\ge\ell$. By \eqref{eq:energy}, $D_L:=n^{-3}\sum_{d\in L}W(d)^2\ll\sqrt{vB}$. The upper bound in Lemma~\ref{lem:collision} gives
\[
1\ll\frac{\lambda^2vB}{\ell^2}\ll T^{-2}\theta^{-5}y,\qquad y=x\tau^{3q+\alpha-6}.
\]
Thus $\theta\ll T^{-2/5}y^{1/5}$. Apply the second bound of Lemma~\ref{lem:two} with $E=B$ and $D=\min(\tau,C'\sqrt{vB})$ for a sufficiently large absolute $C'$. For its output $Y$ we obtain
\begin{align*}
T^{14}<\left(\frac{|Y-Y|}{g^2|Y|}\right)^7&\ll s^{32}B^{24}v^6\ell^{-38}g^{-14}\\
&\ll T^{-48}\theta^{-106}x^{-12}\tau^{50q+6\alpha-94}=T^{-48}\theta^{-106}y^{-12},
\end{align*}
where the last identity uses $86q+18\alpha=166$. Consequently
\[
\theta\ll T^{-2/5}\min\{y^{1/5},y^{-6/53}\}.
\]
Since $y$ runs through a geometric sequence with ratio $1/2$, splitting at $y=1$ shows that these layers contribute $O(T^{-2/5})$.

Combining the three bounds with \eqref{eq:theta} yields
\[
\zeta\ll\tau^{\alpha+q-2}+\tau^{(\alpha+2q-4)/3}+T^{-8/15}+T^{-2/5}.
\]
Choosing $T$ sufficiently large and then $\tau$ sufficiently small in terms of $\varepsilon$ gives a contradiction.
\end{proof}
\begin{proof}[Proof of Theorem~\ref{thm:main}]
Apply Proposition~\ref{prop:large} at $\alpha=1/2$ and use $\tau\ge K^{-1}$.
\end{proof}

\section{Bounds for smaller subsets}
For smaller subsets, a single truncation combined with the unweighted collision estimate gives a further improvement. We use this observation to complete the proof of Theorem~\ref{thm:range}.

\begin{lemma}\label{lem:low}
Let $0<v\le1$ and $0<\zeta<1$. If $L(v)\ge\zeta\tau$, then some nonempty subset $A'\subseteq A$ satisfies
\[
|A'|\gg_\zeta\frac{\tau^2}{v^2}n,\qquad \frac{|A'-A'|}{|A'|}\ll_\zeta\tau^{-25}v^6e^9.
\]
\end{lemma}
\begin{proof}
For $0<t<v$ put $S_t=\{d:tn\le w(d)<vn\}$ and $\mu(t)=n^{-2}\sum_{d\in S_t}w(d)$. Integrating termwise gives $\int_0^v\mu(t)\,dt=L(v)$. Since $\int_0^v(v/t)^{19/25}\,dt=25v/6$, there is a $t\in(0,v)$ such that
\[
\mu:=\mu(t)\ge\frac{\zeta\tau}{5v}(v/t)^{19/25}.
\]
Write $s=|S_t|/n\le\mu/t$. Apply the unweighted bound \eqref{eq:unweighted} with $X=A$, $S=S_t$, followed by Lemma~\ref{lem:two} with $\Omega=G$, $L=\mu^4/s$, $D=\tau$, and $B=E=e$. The same output $A'$ satisfies
\[
|A'|/n\gg\frac{\mu^4}{s\tau}\ge\frac{t\mu^3}{\tau}\gg_\zeta\tau^2v^{-2}(v/t)^{32/25},
\]
\[
\frac{|A'-A'|}{|A'|}\ll\frac{s^{19}e^9}{\mu^{44}}\le e^9t^{-19}\mu^{-25}\ll_\zeta\tau^{-25}v^6e^9.
\]
Since $t<v$, this proves the lemma.
\end{proof}
\begin{proof}[Proof of Theorem~\ref{thm:range}]
The first two rows of Table~\ref{tab:exponents} follow from Proposition~\ref{prop:large}, extending the endpoint $\alpha=26/51$ by monotonicity of the size requirement up to $\alpha=14/17$.

For $14/17\le\alpha\le12/13$, put
\[
q=(25-6\alpha)/11,\qquad v=\tau^\alpha,\qquad g=\tau^{-q}.
\]
We have $q\le1+\alpha$ and $3\alpha\le q+1$. If $e\ge\tau^q$, put $\eta=\varepsilon/2$ and $R=(1-\eta)en/\tau$. Since
\[
\sum_{w(x)<R}w(x)^3\le RE_2(A)=(1-\eta)en^4,
\]
Lemma~\ref{lem:witness} with $B=-A$, $C=\{x:w(x)\ge R\}$ and $\Lambda=\eta e$ gives a subset $A'\subseteq A$ satisfying
\[
|A'|\ge(1-\eta)^2(e/\tau)n\ge(1-\varepsilon)vn,\qquad \frac{|A'-A'|}{|A'|}\ll_\varepsilon e^{-2}\le g^2,
\]
using $q\le1+\alpha$. Assume henceforth that $e<\tau^q$.

Set $\xi=\min(\varepsilon,1/4)$ and $\zeta=\xi/16$. If $L(v)<\zeta\tau$, then $L(v)\le\xi H(v)/8$, and Lemma~\ref{lem:threshold} with both thresholds equal to $v$ gives size at least $(1-\xi)vn$ and ratio
\[
\ll N(v)^2/v^2\le\tau^2v^{-6}\le g^2.
\]
Otherwise Lemma~\ref{lem:low} yields
\[
|A'|\gg_\varepsilon\tau^{2-2\alpha}n,\qquad \frac{|A'-A'|}{|A'|}\ll_\varepsilon\tau^{-25+6\alpha+9q}=g^2.
\]
Here $11q+6\alpha=25$, and $3\alpha-2\ge8/17$ ensures size at least $vn$ for sufficiently small $\tau$ in terms of $\varepsilon$, uniformly in $\alpha$. For $\tau$ bounded below in terms of $\varepsilon$, Proposition~\ref{prop:large} at $\alpha=1/2$ suffices, absorbing the bounded ratio of powers of $\tau$ into the implied constant. Finally use $\tau\ge K^{-1}$.
\end{proof}

\section*{AI assistance}
The main ideas and research strategies of this paper are the author's own. AI tools(GPT-6.2, OpenAI) were used to generate key proofs, refine mathematical arguments, and prepare the manuscript. The author takes full responsibility for the mathematical content of the paper.

\end{document}